\documentclass[11pt,reqno]{amsart}

\usepackage[T1]{fontenc}
\usepackage[utf8]{inputenc}
\usepackage{lmodern}
\usepackage[margin=1in]{geometry}
\usepackage{amsmath,amssymb,amsthm,mathtools}
\usepackage{tikz}
\usetikzlibrary{arrows.meta,calc}
\usepackage{xcolor}
\usepackage{needspace}
\usepackage{float}
\usepackage{microtype}
\usepackage[hidelinks]{hyperref}
\hypersetup{
  pdftitle={Rook equivalence and a multisum extension of Sears' 4phi3 transformation},
  pdfauthor={Samrith Ram and Michael J. Schlosser},
  pdfsubject={Rook theory and terminating basic hypergeometric transformations},
  pdfkeywords={rook theory, Ferrers boards, Sears transformation, basic hypergeometric series, Askey-Wilson polynomials}
}
\theoremstyle{plain}
\newtheorem{theorem}{Theorem}[section]
\newtheorem{lemma}[theorem]{Lemma}
\newtheorem{corollary}[theorem]{Corollary}
\newtheorem{proposition}[theorem]{Proposition}

\theoremstyle{definition}
\newtheorem{definition}[theorem]{Definition}
\newtheorem{remark}[theorem]{Remark}

\usepackage[nameinlink,capitalize]{cleveref}
\crefname{corollary}{Corollary}{Corollaries}
\Crefname{corollary}{Corollary}{Corollaries}
\crefname{proposition}{Proposition}{Propositions}
\Crefname{proposition}{Proposition}{Propositions}
\crefname{lemma}{Lemma}{Lemmas}
\Crefname{lemma}{Lemma}{Lemmas}
\crefname{theorem}{Theorem}{Theorems}
\Crefname{theorem}{Theorem}{Theorems}

\newcommand{\qbinom}[2]{\genfrac{[}{]}{0pt}{}{#1}{#2}_{q}}
\newcommand{\wt}{\operatorname{wt}}
\newcommand{\nw}{\operatorname{nw}}
\newcommand{\rk}{r}

\newcommand{\doi}[1]{\href{https://doi.org/#1}{doi:~\nolinkurl{#1}}}
\newcommand{\arxiv}[1]{\href{https://arxiv.org/abs/#1}{arXiv:~\nolinkurl{#1}}}
\newcommand{\webref}[2]{\href{#1}{#2}}

\title[Rook equivalence and a multisum $_4\phi_3$ transformation]
{Rook equivalence and a multisum extension of\\Sears' $_4\phi_3$ transformation}

\author{Samrith Ram}
\address{Indraprastha Institute of Information Technology Delhi, New Delhi, India}
\email{samrith@iiitd.ac.in}

\author{Michael J. Schlosser}
\address{Fakult\"at f\"ur Mathematik, Universit\"at Wien, Oskar-Morgenstern-Platz 1, A-1090 Vienna, Austria}
\email{michael.schlosser@univie.ac.at}


\begin{document}

\begin{abstract}
We study rook numbers of Ferrers boards assembled from adjacent rectangles. A direct three-rectangle argument gives a rook-theoretic proof of Sears' terminating balanced $_4\phi_3$ transformation and realizes an Askey--Wilson parameter interchange at the associated board specializations. For $n$ adjacent rectangles, conjugation gives a rook-theoretic proof of a multisum transformation that also follows from Andrews' multiple Watson transformation. Divided differences of the rook factorization express the multisum at the board parameter values in terms of a terminating very-well-poised series.
\end{abstract}

\maketitle

\section{Introduction}

We use the following standard basic hypergeometric notation throughout the paper. For an indeterminate $x$ and $N\in\mathbb Z_{\ge0}$, set
\[
(x;q)_N:=\prod_{i=0}^{N-1}(1-xq^i),\qquad
(x_1,\ldots,x_t;q)_N:=\prod_{m=1}^{t}(x_m;q)_N.
\]
For a basic hypergeometric series with one more upper than lower parameter, we write
\[
{}_{r+1}\phi_r\!\left[\begin{matrix}
a_1,\ldots,a_{r+1}\\ b_1,\ldots,b_r
\end{matrix};q,z\right]
:=\sum_{\nu\ge0}
\frac{(a_1,\ldots,a_{r+1};q)_\nu}
     {(q,b_1,\ldots,b_r;q)_\nu}z^\nu.
\]
If one of the upper parameters $a_1,\ldots,a_{r+1}$ is $q^{-k}$ with $k\in\mathbb Z_{\ge0}$, and none of the lower parameters $b_1,\ldots,b_r$
is $q^{-j}$ for any $0\le j<k$, we interpret the terminating series as the finite sum over $0\le\nu\le k$. A terminating ${}_{r+1}\phi_r$ series is called balanced if its parameters satisfy
\[
b_1\cdots b_r=q\,a_1\cdots a_{r+1},
\]
and the argument satisfies $z=q$.
Throughout, $q$ is an indeterminate or a nonzero complex number that is not a root of unity. Parameters are admissible when the displayed denominators are nonzero. The identities hold as rational functions and extend to specializations at which both sides are regular.
We study Ferrers boards assembled from adjacent rectangles. Certain two-rectangle boards are rook equivalent to a single rectangle; combining this collapse with board conjugation gives a direct rook-theoretic proof of Sears' terminating balanced $_4\phi_3$ transformation.

Conjugation for $n$ adjacent rectangles gives a rook-theoretic proof of the multisum transformation in \cref{prop:generic-basic-multisum}, which also follows from Andrews' multiple extension of Watson's transformation~\cite[Theorem~4]{AndrewsWatson}. The divided-difference evaluation in \cref{subsec:divided-differences} expresses both normalized board sums in terms of a common very-well-poised series. We first develop the geometry in the classical $q$-rook theory of Garsia and Remmel~\cite{GR}, then use the $(a;q)$-rook theory of the second author and Yoo~\cite{SchlosserYooElliptic} to track the parameter shifts.

\Needspace{3\baselineskip}
Classical Ferrers-board theory includes the work of Foata and Sch\"utzenberger~\cite{FS} and the factorization and equivalence results of Goldman, Joichi, and White~\cite{GJW1}. For Ferrers boards, ordinary and $q$-rook equivalence coincide. Related developments include augmented boards~\cite{MR}, $m$-level placements~\cite{BLRS}, perfect matchings~\cite{HR}, and Ding's connections with partition varieties~\cite{Ding1,Ding2}. Rook theory also gives orthogonal sequences and models related to Laguerre and Charlier polynomials~\cite{GJW4,Gessel}. Haglund~\cite[Sections~4--5]{HaglundRookHypergeom} related rook numbers and hit numbers to terminating hypergeometric series. In the $q$-rook limit, our single-sum formula recovers Haglund's inversion on regular Ferrers boards.

Earlier combinatorial proofs of the $q$-Pfaff--Saalsch\"utz summation and related identities use ordered set sorting~\cite{AndrewsBressoudSetSorting}, bijections~\cite{Goulden}, rook theory~\cite{SchlosserYooBHS}, and weighted lattice paths~\cite{SchlosserWeightBinomial}; Yee treated both the $q$-Pfaff--Saalsch\"utz summation and a $q$-Sheppard transformation~\cite{Yee}. The rook-theoretic work~\cite{SchlosserYooBHS} also includes Jain's $_4\phi_3$ summation. Joichi and Stanton's bijective framework contains a terminating balanced $_4\phi_3$ transformation equivalent to Sears' transformation after normalization~\cite{JS}. Guo and Zeng's symmetric $_4\phi_3$ identity follows from the specialization
\[
(a,b,c,d,e,f)=(x,y,vq^m,v,xyzq^m,q^{1-n}/z)
\]
of Sears' transformation in the notation of~\cite[Equation~(III.15)]{GRbook}, followed by symmetry in $m,n$~\cite[Equations~(1.1), (1.2)]{GZ}. Since $def=abcq^{1-n}$ and $c/d=q^m$, this is a one-pair $q$-Karlsson--Minton-type specialization. Corteel used generalized particle seas to give bijective proofs of basic hypergeometric identities~\cite{CorteelParticle}.

The Askey--Wilson connection is through the standard representation at $\xi=(t+t^{-1})/2$,
\begin{align*}
p_N(\xi;a_1,a_2,a_3,a_4\mid q)
&=a_1^{-N}(a_1a_2,a_1a_3,a_1a_4;q)_N \\
&\quad\times {}_4\phi_3\!\left[
\begin{matrix}
q^{-N},\ a_1a_2a_3a_4q^{N-1},\ a_1t,\ a_1/t\\
a_1a_2,\ a_1a_3,\ a_1a_4
\end{matrix};q,q\right]
\end{align*}
of the Askey--Wilson polynomial~\cite{AW,GRbook}. Sears' transformations relate the presentations obtained by distinguishing different parameters, and hence express the symmetry in $a_1,a_2,a_3,a_4$~\cite[Equations~(III.15), (III.16)]{GRbook}; see also~\cite{CCG}. In our model the degree is the rook count $k$, the rectangle dimensions specify powers of $q$ in the parameters, and the weight parameter $a$ remains free. The explicit parameter interchange is given after \cref{rem:polynomial-sears}.

Combinatorial models for the Askey--Wilson moment functional include the $q$-Hermite integral evaluation~\cite{ISV}, staircase tableaux~\cite{CW,CSSW}, and formulas involving Motzkin paths, matchings, mixed moments, and connection coefficients~\cite{KS1,KS2}. Corteel, Jonnadula, Keating, and Kim~\cite[Theorem~6.11]{CJKK} prove symmetry of the Askey--Wilson mixed moments and of the expansion coefficients relative to the continuous $q$-Hermite polynomials. This gives parameter symmetry of the polynomials, which yields Sears' transformation upon using the displayed $_4\phi_3$ representation with different distinguished parameters. Koornwinder and Mazzocco study related dualities through degenerate double affine Hecke algebras~\cite{MazzoccoKoornwinderDualities}. The contribution here is a concrete finite rook-equivalence mechanism for adjacent rectangles.

Root-system extensions of Sears' transformation include those of Milne and Newcomb~\cite[Theorem~5.2]{MilneNewcomb}, Kajihara~\cite[Eq.~(3.14)]{KajiharaBDT}, and Bhatnagar and the second author~\cite[Theorems~5.3, 5.6, and 5.9]{BhatnagarSchlosserSears}. For related elliptic Bailey transformations on root systems, see~\cite{BhatnagarSecondAuthor}. \Cref{thm:basic-multisum} equates sums over weak compositions of $k$ associated with an $n$-block Ferrers board and its conjugate. The factors in these sums couple successive blocks through the partial sums $K_j$ and $S_j$, which record the cumulative rook counts on the two boards. In the three-block case, the underlying rook transformation specializes to \cref{thm:rook-sears} (as shown in \cref{prop:sears-from-multisum}); evaluating its rectangular rook numbers gives Sears' terminating balanced $_4\phi_3$ transformation, \cref{cor:sears-balanced}. The generic form in \cref{prop:generic-basic-multisum} gives Sears directly at $n=2$.

Our paper is organized as follows: \Cref{sec:q-rook} develops the elementary $q$-rook geometry. \Cref{sec:aq-rook} introduces the weighted theory and convolution formulas. \Cref{sec:sears} proves the rook-theoretic multisum and Sears identities. \Cref{sec:basic-multisum} gives the normalized multisum, its generic-parameter form, and its single-sum evaluation.

The main rook-theoretic results were first announced at the Joint meeting of the NZMS, AustMS and AMS, held at the University of Auckland from December 9 to 13, 2024. The corresponding slides are available at \url{https://www.mat.univie.ac.at/~schlosse/pdf/rook-equiv-talk.pdf}.

\section{\texorpdfstring{$q$}{q}-Rook numbers of Ferrers boards}\label{sec:q-rook}

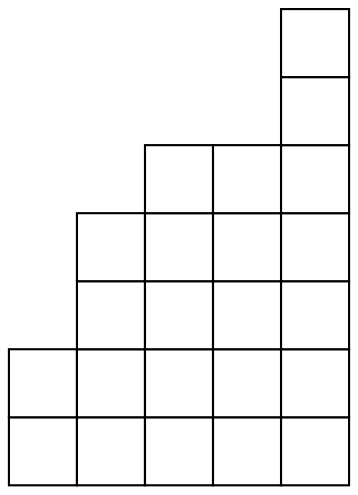
\begin{figure}[ht]
\centering
\begin{tikzpicture}[scale=.45]
  \foreach \x/\h in {1/2,2/4,3/5,4/5,5/7}{
    \foreach \y in {1,...,\h}{
      \draw[fill=white] (\x-1,\y-1) rectangle (\x,\y);
    }
  }
\end{tikzpicture}
\caption{The Ferrers board $B=(2,4,5,5,7)$.}
\label{fig:ferrers-24557}
\end{figure}

No prior knowledge of rook theory is assumed in this section; we begin by spelling out the elementary conventions used throughout the paper. A Ferrers board is a finite set of unit square cells arranged in columns, with all columns bottom-justified and with column heights weakly increasing from left to right. Thus we write
\[
B=(b_1,b_2,\ldots,b_n),\qquad 0\le b_1\le b_2\le\cdots\le b_n,
\]
where $b_i$ is the height of the $i$th column. The cell in column $i$ and row $r$ is denoted by $(i,r)$, with rows counted from bottom to top. The rectangular board $(m^l)$ is the Ferrers board consisting of $l$ columns, each of height $m$. For example, \cref{fig:ferrers-24557} displays the Ferrers board $(2,4,5,5,7)$.

A placement of $j$ rooks on $B$ is a choice of $j$ cells of $B$. It is nonattacking if no two chosen cells lie in the same row or in the same column. Given a nonattacking placement $P$, each rook cancels all cells strictly to its right in the same row and all cells strictly below it in the same column; the cells occupied by rooks are removed as well. Let $u_B(P)$ be the number of cells of $B$ that are neither occupied nor cancelled. The $j$th $q$-rook number of the board $B$ is defined by
\[
\rk_j(B):=\sum_P q^{u_B(P)},
\]
where the sum is over all nonattacking placements $P$ of $j$ rooks on $B$. In the formal $q=1$ specialization, this becomes the ordinary number of nonattacking placements of $j$ rooks.

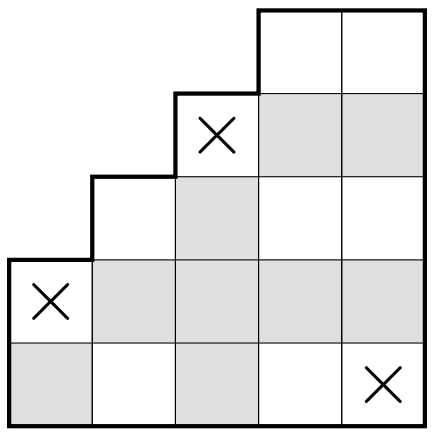
\begin{figure}[htbp]
\centering
\begin{tikzpicture}[scale=.55]

  \foreach \x/\y in {1/1,2/1,3/1,4/1} {\fill[gray!25] (\x,\y) rectangle ++(1,1);}
  
  \fill[gray!25] (0,0) rectangle ++(1,1);
  
  \foreach \x/\y in {3/3,4/3} {\fill[gray!25] (\x,\y) rectangle ++(1,1);}
  
  \foreach \y in {0,1,2} {\fill[gray!25] (2,\y) rectangle ++(1,1);}

  \foreach \x/\h in {0/2,1/3,2/4,3/5,4/5} {
    \draw[very thin] (\x,0) rectangle ++(1,\h);
    \foreach \y in {1,2,3,4} {\ifnum\y<\h\relax\draw[very thin] (\x,\y) -- (\x+1,\y);\fi}
  }
  \draw[thick] (0,0) -- (0,2) -- (1,2) -- (1,3) -- (2,3) -- (2,4) -- (3,4) -- (3,5) -- (5,5) -- (5,0) -- cycle;
  
  \node at (.5,1.5) {\Large $\times$};
  \node at (2.5,3.5) {\Large $\times$};
  \node at (4.5,.5) {\Large $\times$};
\end{tikzpicture}
\caption{A nonattacking rook placement $P$ on the Ferrers board $B=(2,3,4,5,5)$. The shaded cells are cancelled by the rooks. In this case $u_B(P)=7$.}
\label{fig:rook-placement}
\end{figure}

Two Ferrers boards are rook equivalent if all their ordinary rook numbers agree, and $q$-rook equivalent if all their $q$-rook numbers agree. For Ferrers boards these notions coincide~\cite{FS,GR}, so we use ``rook equivalent'' for both.

The column heights of the conjugate board are the positive row lengths of the original board read from top to bottom. This corresponds to reflecting the cell diagram across the line of slope $-1$ through the bottom-right corner of its displayed rectangle and translating it into the bottom-justified position. A board with no cells has a width-zero conjugate.

For Ferrers boards $B_1$ and $B_2$ such that the last column of $B_1$ has height at most the height of the first column of $B_2$, write $B_1+B_2$ for the Ferrers board obtained by placing $B_2$ immediately to the right of $B_1$. This notation extends naturally to sums $B_1+\cdots+B_n$ of several adjacent boards. In particular, for a Ferrers board $B$, $B+(m^l)$ denotes the board obtained by adding $l$ columns of height $m$ to the right of $B$, whenever the resulting column heights are still weakly increasing. We define $(m^l)+B$ similarly.
The width-zero board $()$, also written $(m^0)$, is the identity for concatenation and has only the empty placement, of weight one. Columns of height zero count toward the displayed width. We use the standard $q$-number and $q$-factorial
\[
[n]_q:=\frac{1-q^n}{1-q},\qquad [n]_q!:=[1]_q[2]_q\cdots[n]_q,
\]
with the empty-product convention $[0]_q!:=1$, and the Gaussian binomial coefficient
\[
\qbinom{m}{j}:=\frac{[m]_q!}{[j]_q![m-j]_q!}.
\]
Throughout, we use the standard vanishing convention that $\qbinom{N}{r}=0$ and $[N]_q!/[N-r]_q!=0$ unless $0\le r\le N$. Similarly, any summand in a rook-number convolution for which a displayed board has a negative column height is understood to be zero; in such a summand no negative factorial or negative-height board is evaluated. This convention lets us write the sums below over $0\le j\le k$ rather than over the corresponding natural restricted ranges.

\Needspace{7\baselineskip}
The following standard product formula gives the $q$-rook numbers of a rectangle~\cite[Section~1]{GR}.

\begin{lemma}\label[lemma]{lem:rect-q}
The $j$th $q$-rook number of the rectangular board $B=(m^l)$ is given by
\[
\rk_j(B)=q^{(m-j)(l-j)}\qbinom{m}{j}\frac{[l]_q!}{[l-j]_q!}.
\]
\end{lemma}

The following elementary consequence of the rook factorization theorem is the first instance of the rectangular collapse used in our proof of Sears' transformation.

\begin{lemma}\label[lemma]{lem:two-rect-equiv}
Let $m_1,l_1,l_2$ be nonnegative integers and put $m_2=m_1+l_1+l_2$. Then the board
\[
B=(m_1^{l_1})+(m_2^{l_2})
\]
is rook equivalent to the rectangular board $C=((m_1+l_2)^{l_1+l_2})$.
\end{lemma}

\begin{proof}
By the Goldman--Joichi--White factorization theorem~\cite{GJW1}, two Ferrers boards with the same number of columns are rook equivalent if their multisets of column offsets $b_i-i+1$ agree. The two blocks of $B$ contribute the integer intervals
\[
[m_1-l_1+1,m_1]\qquad\text{and}\qquad
[m_2-l_1-l_2+1,m_2-l_1]=[m_1+1,m_1+l_2],
\]
where an interval is empty if its lower endpoint exceeds its upper endpoint. Their multiset union is $[m_1-l_1+1,m_1+l_2]$, which is exactly the offset multiset of $C$. Hence $B$ and $C$ are rook equivalent.
\end{proof}

We next record the convolution recurrences obtained by appending a rectangle $(m^l)$ to the right or left of a Ferrers board $B$, whenever the indicated concatenation is a Ferrers board. A direct decomposition of a rook placement gives
\begin{equation}\label{eq:q-conv-right}
\rk_k(B+(m^l))=\sum_{j=0}^{k}\rk_j(B)\rk_{k-j}((m-j)^l).
\end{equation}
Similarly,
\begin{equation}\label{eq:q-conv-left}
\rk_k((m^l)+B)=\sum_{j=0}^{k}\rk_j((m^l))\rk_{k-j}(B^{(j)}),
\end{equation}
where, for each board $B=(b_1,b_2,\ldots)$, we write $B^{(j)}$ for the board $(b_1-j,b_2-j,\ldots)$.

When the right factor has positive width, the rows of the $j$ rooks chosen on the left meet every column on the right. Deleting those rows gives the indicated shifted board for the remaining rooks. The uncancelled-cell counts add, so the weights multiply and summing over $j$ gives the formulas.

\begin{figure}[htbp]
\centering
\begin{tikzpicture}[
    x=1cm,
    y=1cm,
    line cap=round,
    line join=round,
    >=Stealth,
    every node/.style={font=\small},
    board/.style={draw, fill=white, line width=0.45pt},
    dim/.style={<->, thin, >=Stealth}
]

\def\lone{1.60}
\def\ltwo{0.80}
\def\lthree{0.80}
\def\mone{1.00}
\def\mtwo{1.60}
\def\mthree{3.20}

\pgfmathsetmacro{\xone}{\lone}
\pgfmathsetmacro{\xtwo}{\lone + \ltwo}
\pgfmathsetmacro{\xthree}{\lone + \ltwo + \lthree}

\draw[board] (0,0) rectangle (\xone,\mone);
\draw[board] (\xone,0) rectangle (\xtwo,\mtwo);
\draw[board] (\xtwo,0) rectangle (\xthree,\mthree);

\coordinate (P) at (0,{0.5*\mone});
\coordinate (Q) at (\xone,{0.5*(\mone+\mtwo)});
\coordinate (R) at ({\xone+0.5*\ltwo},\mtwo);
\coordinate (S) at ({\xtwo+0.5*\lthree},\mthree);

\draw[thick] (P) -- (Q);
\draw[thick] (R) -- (S);

\node[left=2pt, fill=white, inner sep=1pt] at (P) {$P$};
\node[above left=1pt, fill=white, inner sep=1pt] at (Q) {$Q$};
\node[above left=3pt, inner sep=1pt] at (R) {$R$};
\node[above=2pt, fill=white, inner sep=1pt] at (S) {$S$};
\fill (P) circle (1.1pt);
\fill (Q) circle (1.1pt);
\fill (R) circle (1.1pt);
\fill (S) circle (1.1pt);

\draw[dim] (0,-0.28) -- node[below=2pt] {$l_1$} (\xone,-0.28);
\draw[dim] (\xone,-0.28) -- node[below=2pt] {$l_2$} (\xtwo,-0.28);
\draw[dim] (\xtwo,-0.28) -- node[below=2pt] {$l_3$} (\xthree,-0.28);
\draw[thin] (0,0) -- (0,-0.16);
\draw[thin] (\xone,0) -- (\xone,-0.16);
\draw[thin] (\xtwo,0) -- (\xtwo,-0.16);
\draw[thin] (\xthree,0) -- (\xthree,-0.16);

\draw[dim] (-0.55,0) -- node[left=4pt, fill=white, inner sep=1pt] {$m_1$} (-0.55,\mone);

\draw[dim] (\xthree+0.70,0) -- node[left=4pt, fill=white, inner sep=1pt] {$m_2$} (\xthree+0.70,\mtwo);
\draw[dim] (\xthree+1.25,0) -- node[right=4pt, fill=white, inner sep=1pt] {$m_3$} (\xthree+1.25,\mthree);

\end{tikzpicture}
\caption{A Ferrers board formed by three adjacent rectangles. The segments $PQ$ and $RS$ have slopes $1/2$ and $2$, respectively.}
\label{fig:three-rectangles}
\end{figure}
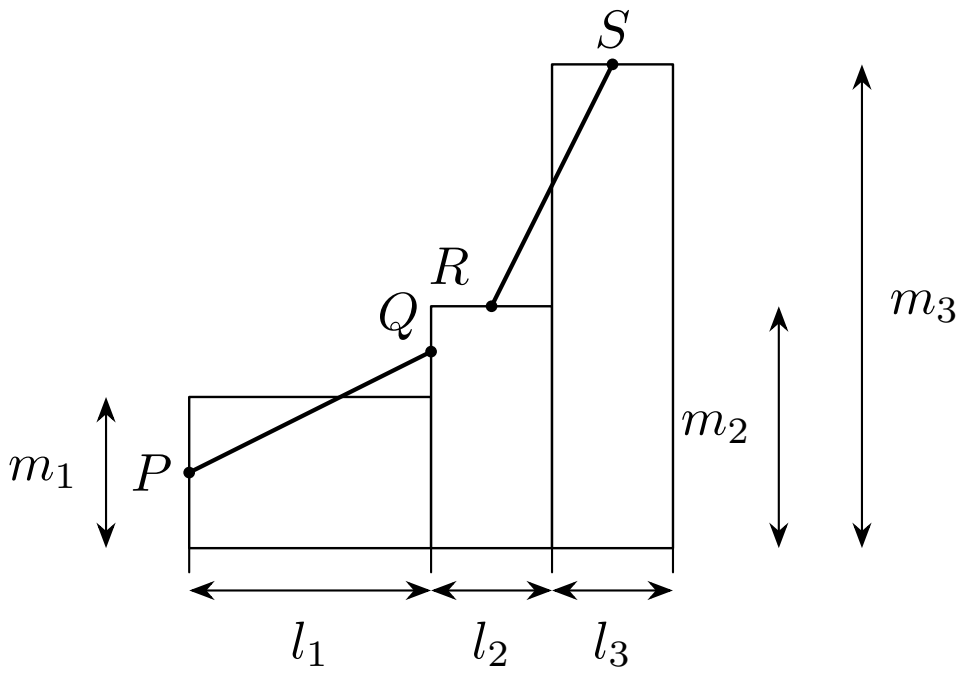

We now consider the Ferrers board $(m_1^{l_1})+(m_2^{l_2})+(m_3^{l_3})$ formed by three adjacent rectangles, so the heights are weakly increasing. It is shown schematically in \cref{fig:three-rectangles}. We set up a Cartesian coordinate system with the origin at the bottom-left corner of this board. Consider the points $P$ and $Q$ with coordinates
\[
P=\left(0,\frac{m_1}{2}\right),\qquad
Q=\left(l_1,\frac{m_1+m_2}{2}\right).
\]
Let $R$ and $S$ denote the midpoints of the top sides of the second and third rectangles, respectively. These points have coordinates
\[
R=\left(l_1+\frac{l_2}{2},m_2\right),\qquad
S=\left(l_1+l_2+\frac{l_3}{2},m_3\right).
\]
In the nondegenerate case $l_1>0$ and $l_2+l_3>0$, the line segments $PQ$ and $RS$ have slopes $1/2$ and $2$, respectively, precisely when
\[
m_2=l_1,
\qquad
m_3=l_1+l_2+l_3.
\]
For the rest of the calculation, assume $m_2=l_1$ and $m_3=l_1+l_2+l_3$.

We apply \eqref{eq:q-conv-left} with $m=m_1$, $l=l_1$, and $B=(m_2^{l_2})+(m_3^{l_3})$:
\[
\rk_k((m_1^{l_1})+B)=\sum_{j=0}^{k}\rk_j((m_1^{l_1}))\rk_{k-j}(B^{(j)}).
\]
Here
\[
B^{(j)}=((m_2-j)^{l_2})+((m_3-j)^{l_3})=((l_1-j)^{l_2})+((m_3-j)^{l_3}).
\]
For each nonzero summand, $m_3-j=(l_1-j)+l_2+l_3$, so \cref{lem:two-rect-equiv} applies to $B^{(j)}$.
Therefore
\begin{align}
\rk_k((m_1^{l_1})+B)
&=\sum_{j=0}^{k}\rk_j((m_1^{l_1}))\rk_{k-j}(B^{(j)})\notag\\
&=\sum_{j=0}^{k}
\left(q^{(m_1-j)(l_1-j)}\qbinom{m_1}{j}\frac{[l_1]_q!}{[l_1-j]_q!}\right)\notag\\
&\qquad\quad\;\;\times
\left(q^{(l_1+l_3-k)(l_2+l_3-k+j)}
\qbinom{l_1-j+l_3}{k-j}\frac{[l_2+l_3]_q!}{[l_2+l_3-k+j]_q!}\right).
\label{eq:three-rect-q-eval}
\end{align}
Here the last equality follows from \cref{lem:rect-q}.

\begin{lemma}\label[lemma]{lem:conj-three}
Let $0\le m_1\le m_2\le m_3$. The conjugate of $(m_1^{l_1})+(m_2^{l_2})+(m_3^{l_3})$, with zero-height columns added on the left to reach a total of $m_3$ columns, is $(M_1^{L_1})+(M_2^{L_2})+(M_3^{L_3})$, where
\[
(M_1,M_2,M_3)=(l_3,l_2+l_3,l_1+l_2+l_3),
\qquad
(L_1,L_2,L_3)=(m_3-m_2,m_2-m_1,m_1).
\]
\end{lemma}

\begin{proof}
Reading rows $m_3$ through $1$ from top to bottom gives $m_3-m_2$ rows of length $l_3$, then $m_2-m_1$ of length $l_2+l_3$, then $m_1$ of length $l_1+l_2+l_3$. These lengths are the column heights of the padded conjugate.
\end{proof}

Evaluating the $k$th $q$-rook number of a three-rectangle board in two ways gives the following transformation.

\begin{theorem}\label{thm:q-rook-transformation}
Let $b,c,d,m$ be nonnegative integers with $m\le b$. Then, for every integer $k\ge0$,
\begin{align}
&\sum_{j=0}^{k}q^{(m-j)(b-j)+(b+d-k)(c+d-k+j)}
\qbinom{m}{j}\frac{[b]_q!}{[b-j]_q!}
\qbinom{b+d-j}{k-j}\frac{[c+d]_q!}{[c+d-k+j]_q!}
\notag\\
&\quad =\sum_{j=0}^{k}q^{(d-j)(c+d-j)+(c+d+m-k)(b-k+j)}
\qbinom{d}{j}\frac{[c+d]_q!}{[c+d-j]_q!}
\qbinom{c+d+m-j}{k-j}\frac{[b]_q!}{[b-k+j]_q!}.
\label{eq:q-rook-transformation}
\end{align}
\end{theorem}

\begin{proof}
Consider the three-rectangle Ferrers board
\[
B=(m^b)+(b^c)+((b+c+d)^d).
\]
Equation~\eqref{eq:three-rect-q-eval}, with $(m_1,l_1,l_2,l_3)=(m,b,c,d)$, gives the evaluation
\begin{align}
\rk_k(B)
&=\sum_{j=0}^{k}q^{(m-j)(b-j)+(b+d-k)(c+d-k+j)}
\qbinom{m}{j}\frac{[b]_q!}{[b-j]_q!}
\notag\\[-2pt]
&\qquad\quad\times
\qbinom{b+d-j}{k-j}\frac{[c+d]_q!}{[c+d-k+j]_q!}.
\label{eq:B-q-eval}
\end{align}
By \cref{lem:conj-three}, the conjugate board, with possible leading zero-height columns added, is represented by
\[
B'=(d^{c+d})+((c+d)^{b-m})+((b+c+d)^m).
\]
Adding zero-height columns changes neither rook placements nor their $q$-weights. Conjugation induces a bijection on nonattacking rook placements; under the reflection, cells to the right of a rook correspond to cells below the reflected rook, and conversely, so occupied, cancelled, and uncancelled cells are preserved. Hence $\rk_k(B)=\rk_k(B')$. Applying \eqref{eq:q-conv-left} to $B'$, written as
\[
B'=(d^{c+d})+D,
\qquad
D:=((c+d)^{b-m})+((b+c+d)^m),
\]
gives
\[
\rk_k(B')=\sum_{j=0}^{k}\rk_j((d^{c+d}))\rk_{k-j}(D^{(j)}).
\]
Here
\[
D^{(j)}=((c+d-j)^{b-m})+((b+c+d-j)^m).
\]
For each nonzero summand, $b+c+d-j=(c+d-j)+(b-m)+m$, so \cref{lem:two-rect-equiv} shows that $D^{(j)}$ is rook equivalent to $((c+d+m-j)^b)$.
Therefore
\[
\rk_k(B')=\sum_{j=0}^{k}\rk_j((d^{c+d}))\rk_{k-j}((c+d+m-j)^b).
\]
Using \cref{lem:rect-q} on both rectangular factors, we obtain
\begin{align}
\rk_k(B')
&=\sum_{j=0}^{k}q^{(d-j)(c+d-j)+(c+d+m-k)(b-k+j)}
\qbinom{d}{j}\frac{[c+d]_q!}{[c+d-j]_q!}
\notag\\[-2pt]
&\qquad\quad\times
\qbinom{c+d+m-j}{k-j}\frac{[b]_q!}{[b-k+j]_q!}.
\label{eq:Bprime-q-eval}
\end{align}
Finally, \eqref{eq:B-q-eval} and \eqref{eq:Bprime-q-eval} are two evaluations of the same rook number, so \eqref{eq:q-rook-transformation} follows.
\end{proof}

In basic hypergeometric notation, \cref{thm:q-rook-transformation} gives a transformation between two terminating $_3\phi_2$ series.

\begin{corollary}\label[corollary]{cor:q-rook-hyper}
For nonnegative integers $b,c,d,m,k$ with $m\le b$ and $k\le\min(b,c+d)$,
\begin{equation}
{}_3\phi_2\!\left[
\begin{matrix}q^{-k},\ q^{-b},\ q^{-m}\\ q^{-b-d},\ q^{1+c+d-k}\end{matrix};q,q\right]
=
\frac{(q^{-b},q^{-m-c-d};q)_k}{(q^{-c-d},q^{-b-d};q)_k}\,
{}_3\phi_2\!\left[
\begin{matrix}q^{-k},\ q^{-c-d},\ q^{-d}\\ q^{-m-c-d},\ q^{1+b-k}\end{matrix};q,q\right].
\label{eq:q-rook-3phi2}
\end{equation}
\end{corollary}

\begin{proof}
Let $T_j$ and $U_j$ be the summands on the two sides of \cref{thm:q-rook-transformation}. The bound on $k$ ensures $T_0U_0\ne0$. Dividing by $T_0$ and $U_0$, respectively, and rewriting the Gaussian coefficients and factorial quotients as $q$-shifted factorials gives the two terminating $_3\phi_2$ series in \eqref{eq:q-rook-3phi2}. The quotient $U_0/T_0$ simplifies to the prefactor in \eqref{eq:q-rook-3phi2}, so \cref{thm:q-rook-transformation} gives the result.
\end{proof}

\begin{remark}\label[remark]{rem:q-sheppard-qrook}
As in \cref{rem:polynomial-sears}, the integral restrictions on $b,c,d,m$ in \cref{cor:q-rook-hyper} may be removed by a polynomial argument. Put
\[
x=q^{-b},\qquad y=q^{-m},\qquad z=q^{-c},\qquad w=q^{-d}.
\]
Then \eqref{eq:q-rook-3phi2} becomes
\begin{equation*}
{}_3\phi_2\!\left[
\begin{matrix}
q^{-k},\ x,\ y\\
xw,\ q^{1-k}/(zw)
\end{matrix};q,q\right]
=
\frac{(x,yzw;q)_k}{(zw,xw;q)_k}\,
{}_3\phi_2\!\left[
\begin{matrix}
q^{-k},\ zw,\ w\\
yzw,\ q^{1-k}/x
\end{matrix};q,q\right].
\end{equation*}
After clearing denominators, this is a Laurent-polynomial identity in $x,y,z,w$. The grid of admissible powers of $q$ is Zariski dense by the argument in \cref{rem:polynomial-sears}.
Equivalently, with $B=x$, $C=y$, $D=xw$, and $E=q^{1-k}/(zw)$, this generic form is
\[
{}_3\phi_2\!\left[
\begin{matrix}
q^{-k},\ B,\ C\\
D,\ E
\end{matrix};q,q\right]
=
\frac{(B,Cq^{1-k}/E;q)_k}{(q^{1-k}/E,D;q)_k}\,
{}_3\phi_2\!\left[
\begin{matrix}
q^{-k},\ q^{1-k}/E,\ D/B\\
Cq^{1-k}/E,\ q^{1-k}/B
\end{matrix};q,q\right],
\]
which is an equivalent form of the terminating $q$-Sheppard $_3\phi_2$ transformation~\cite{GRbook,Yee}.
\end{remark}

\section{\texorpdfstring{$(a;q)$}{(a;q)}-rook numbers}\label{sec:aq-rook}

Following the $(a;q)$-rook theory introduced by the second author and Yoo~\cite{SchlosserYooBHS,SchlosserYooElliptic}, the $(a;q)$-weight of an integer $k$ is defined by
\begin{equation}\label{eq:aq-weight}
w_{a;q}(k)=\frac{1-aq^{2k+1}}{1-aq^{2k-1}}q^{-1}.
\end{equation}
We also use the associated $(a;q)$-number
\begin{equation}\label{eq:aq-number}
[x]_{a;q}:=\frac{(1-q^x)(1-aq^x)}{(1-q)(1-aq)}q^{1-x},
\end{equation}
where, if $x$ is not integral, the expression is understood formally in the variable $Y=q^x$. For integral $x=n$ this reduces to $[n]_q$ in the limit $a\to\infty$. All $(a;q)$-rook weights and formulas below are interpreted for parameter values avoiding the displayed denominator zeros, or equivalently as rational-function identities after clearing denominators. Given a Ferrers board $B$, let $N_k(B)$ denote the set of all nonattacking rook placements of $k$ rooks in $B$. We use the cancellation convention of \cref{sec:q-rook}. Let $U_B(P)$ be the set of cells of $B$ that are neither occupied nor cancelled by $P$.

A schematic example of a nonattacking rook placement, with cancelled and uncancelled cells indicated, is shown in \cref{fig:rook-placement}.

\begin{definition}\label[definition]{def:aq-rook-number}
The $k$th $(a;q)$-rook number of $B$ is defined by
\[
\rk_k(a;q;B):=\sum_{P\in N_k(B)}\wt(P),
\]
where
\[
\wt(P):=\prod_{(i,j)\in U_B(P)} w_{a;q}\bigl(i-j-\nw_{(i,j)}(P)\bigr),
\]
and $\nw_{(i,j)}(P)$ denotes the number of rooks in $P$ that are northwest of the cell $(i,j)$; that is, a cell $(s,t)$ is northwest of the cell $(i,j)$ if and only if $s<i$ and $t>j$.
\end{definition}

Column indices refer to the displayed column-height sequence, including any retained zero-height columns. Inserting $h$ leading zero-height columns shifts the column indices of later cells by $h$, and hence shifts each cell's weight argument $t=i-j-\nw_{(i,j)}(P)$ to $t+h$. Since
\[
w_{a;q}(t+h)=w_{aq^{2h};q}(t),
\]
inserting $h$ leading zero-height columns has the same effect on the cell weights as replacing $a$ by $aq^{2h}$. To preserve the original weights after inserting the columns, replace $a$ by $aq^{-2h}$.

The second author and Yoo~\cite[Prop.~15]{SchlosserYooElliptic} obtained the following product formula for the $(a;q)$-rook numbers of a rectangular board.

\begin{lemma}\label[lemma]{lem:aq-rectangle}
For nonnegative integers $m,l$ and $0\le k\le \min\{m,l\}$,
\[
\rk_k(a;q;(m^l))=q^{\binom{k+1}{2}-lm}
\qbinom{l}{k}\frac{[m]_q!}{[m-k]_q!}
\frac{(aq^{l-m-k};q)_k(aq^{1+2l-2m};q^2)_{m-k}}
{(aq^{1-2m};q^2)_m}.
\]
\end{lemma}

For an arbitrary Ferrers board, the $(a;q)$-rook numbers occur as coefficients in the following factorization of the second author and Yoo~\cite[Thm.~3.2]{SchlosserYooBHS}.
In this formula, $[x]_{\alpha;q}$ denotes the number in \eqref{eq:aq-number}.

\begin{theorem}\label{thm:factorization-aq}
For any Ferrers board $B=(b_1,\ldots,b_n)$, we have
\[
\prod_{i=1}^{n}[z+b_i-i+1]_{a q^{2(i-1-b_i)};q}
=\sum_{k=0}^{n}\rk_{n-k}(a;q;B)\prod_{j=1}^{k}[z-j+1]_{a q^{2(j-1)};q}.
\]
\end{theorem}

We shall say that two Ferrers boards are $(a;q)$-rook-equivalent if their $(a;q)$-rook numbers agree for every number of rooks. A restricted version of the equivalence principle stated earlier extends to this setting. The products on the right-hand side of \cref{thm:factorization-aq} are Laurent polynomials in $Y=q^z$. The product indexed by $k$ has no power below $Y^{-k}$, and the coefficient of $Y^{-k}$ is
\[
\frac{q^{\binom{k+1}{2}}}{(1-q)^k(aq;q^2)_k}\ne0.
\]
Consequently, these products are linearly independent, so the expansion coefficients are unique. In the product on the left-hand side of the factorization in \cref{thm:factorization-aq}, the $i$th factor is $[z+d_i]_{aq^{-2d_i};q}$, where $d_i=b_i-i+1$. Thus two boards with the same number of columns and the same multiset of offsets are $(a;q)$-rook-equivalent.

\begin{corollary}\label[corollary]{cor:aq-two-rect-equiv}
The board $B=(m_1^{l_1})+(m_2^{l_2})$ is $(a;q)$-rook-equivalent to the rectangular board $((m_1+l_2)^{l_1+l_2})$ when $m_2=m_1+l_1+l_2$.
\end{corollary}

\begin{proof}
The proof of \cref{lem:two-rect-equiv} shows that these two boards have the same number of columns and the same multiset of offsets $b_i-i+1$. The result therefore follows from the preceding paragraph.
\end{proof}

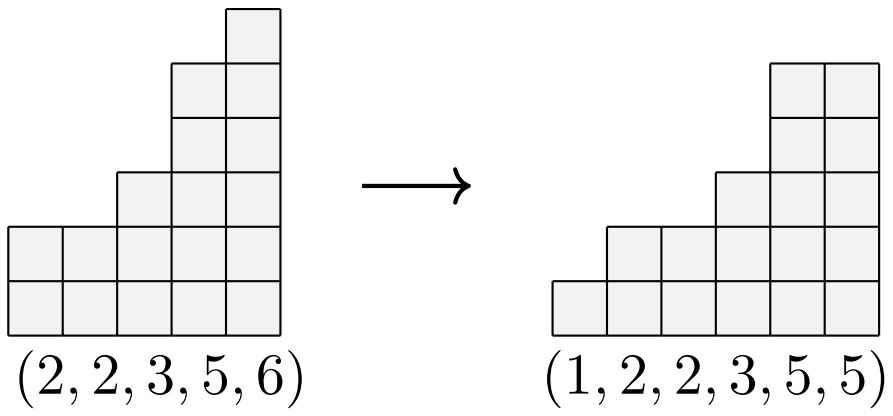
\begin{figure}[t]
\centering
\begin{tikzpicture}[scale=.36, cell edge/.style={line width=.4pt}]
\newcommand{\fboard}[2]{
  \foreach \col/\height in {#2}{
    \fill[gray!10] (#1+\col-1,0) rectangle (#1+\col,\height);
  }

  \foreach \col/\height [remember=\height as \previousheight (initially 0)] in {#2}{
    \foreach \row in {0,...,\height}{
      \draw[cell edge] (#1+\col-1,\row) -- (#1+\col,\row);
    }
    \draw[cell edge] (#1+\col,0) -- (#1+\col,\height);
    \ifnum\height>\previousheight
      \draw[cell edge] (#1+\col-1,\previousheight) -- (#1+\col-1,\height);
    \fi
  }
}
\fboard{0}{1/2,2/2,3/3,4/5,5/6}
\node at (2.8,-.8) {$(2,2,3,5,6)$};
\draw[->,thick] (6.5,2.75)--(8.5,2.75);
\fboard{10}{1/1,2/2,3/2,4/3,5/5,6/5}
\node at (13,-.8) {$(1,2,2,3,5,5)$};
\end{tikzpicture}
\caption{The conjugate board of $(2,2,3,5,6)$ is $(1,2,2,3,5,5)$.}
\label{fig:conjugate-board}
\end{figure}

\Cref{fig:conjugate-board} illustrates the conjugation convention from \cref{sec:q-rook} for a specific Ferrers board.

The following lemma records the relation between the $(a;q)$-rook numbers of a board and its conjugate board.

\begin{lemma}\label[lemma]{lem:conjugate-aq}
Let $B$ be a Ferrers board with $l$ displayed columns and maximum height $m$ (taken to be zero for the width-zero board). If $B'$ is the conjugate board of $B$, then, for every integer $k\ge0$,
\[
\rk_k(a;q;B)=\rk_k(aq^{2(l-m)};q;B').
\]
\end{lemma}

\begin{proof}
Consider the cell map from a board to its conjugate that sends the cell $(i,j)$ in $B$ to the cell $(m+1-j,l+1-i)$ in $B'$. It carries nonattacking rook placements in $B$ bijectively to nonattacking rook placements in $B'$. Moreover, if $P'$ is the placement corresponding to $P$, then this cell map carries $U_B(P)$ bijectively onto $U_{B'}(P')$, since cells occupied or cancelled by $P$ correspond exactly to cells occupied or cancelled by $P'$. From the definition,
\[
\rk_k(a;q;B)=\sum_{P\in N_k(B)}\prod_{(i,j)\in U_B(P)}w_{a;q}\bigl(i-j-\nw_{(i,j)}(P)\bigr).
\]
If $(i,j)\in U_B(P)$, then
\[
\nw_{(i,j)}(P)=\nw_{(m+1-j,l+1-i)}(P'),
\]
since cells northwest of $(i,j)$ in $B$ correspond precisely to cells northwest of $(m+1-j,l+1-i)$ in $B'$. On the other hand, $w_{a;q}(s+t)=w_{a q^{2t};q}(s)$ for all integers $s$ and $t$, and hence
\begin{align*}
&w_{a;q}\bigl(i-j-\nw_{(i,j)}(P)\bigr)\\
&\qquad =w_{a q^{2(l-m)};q}\bigl((m+1-j)-(l+1-i)-\nw_{(m+1-j,l+1-i)}(P')\bigr).
\end{align*}
Summing over corresponding placements gives the result.
\end{proof}

Splitting a rook placement between two adjacent boards gives the following convolution formula.

\begin{lemma}\label[lemma]{lem:aq-convolution-two}
Let $B_1$ and $B_2$ be Ferrers boards such that $B_1+B_2$ is defined, and suppose that $B_1$ has $l_1$ columns. Then, for every integer $k\ge0$,
\[
\rk_k(a;q;B_1+B_2)=\sum_{k_1+k_2=k}\rk_{k_1}(a;q;B_1)
\rk_{k_2}(a q^{2(l_1-k_1)};q;B_2^{(k_1)}),
\]
where the sum is taken over all pairs $(k_1,k_2)$ of nonnegative integers with sum $k$.
\end{lemma}

\begin{figure}[t]
\centering
\begin{tikzpicture}[x=4mm,y=4mm,>=Stealth,font=\small]
  
  \foreach \col/\row in {3/2,6/5,8/6,13/8,14/10,18/11}{
    \fill[gray!25] (\col-1,0) rectangle (\col,\row-1);
    \fill[gray!25] (\col,\row-1) rectangle (19,\row);
  }
  \foreach \left/\right/\height in {0/3/3,3/7/5,7/11/7,11/15/10,15/19/11}{
    \draw[step=4mm,gray!55,very thin] (\left,0) grid (\right,\height);
  }
  \draw (0,0) -- (0,3) -| (3,5) -| (7,7) -| (11,10)
    -| (15,11) -| (19,0) -- cycle;
  \draw[thick] (9,0) -- (9,7);
  \foreach \col/\row in {3/2,6/5,8/6,13/8,14/10,18/11}
    \node at (\col-.5,\row-.5) {$\times$};
  \draw[thick] (15,3) rectangle (16,4);
  \node[above] at (5,5) {$B_1$};
  \node[above] at (13,10) {$B_2$};
  \draw[->] (9,-.7) -- (15.5,-.7) node[right] {$\hat i$};
  \draw[->] (0,-2) -- (15.5,-2) node[right] {$i$};
  \draw[->] (20,0) -- (20,3.5) node[above] {$j$};
  \draw[->] (22,1) -- (22,3.5) node[above] {$\hat j$};
\end{tikzpicture}
\caption{Convolution formula for the rook numbers of $B_1+B_2$. The hatted coordinates are measured after the rows cancelled by rooks in $B_1$ are deleted.}
\label{fig:convolution}
\end{figure}
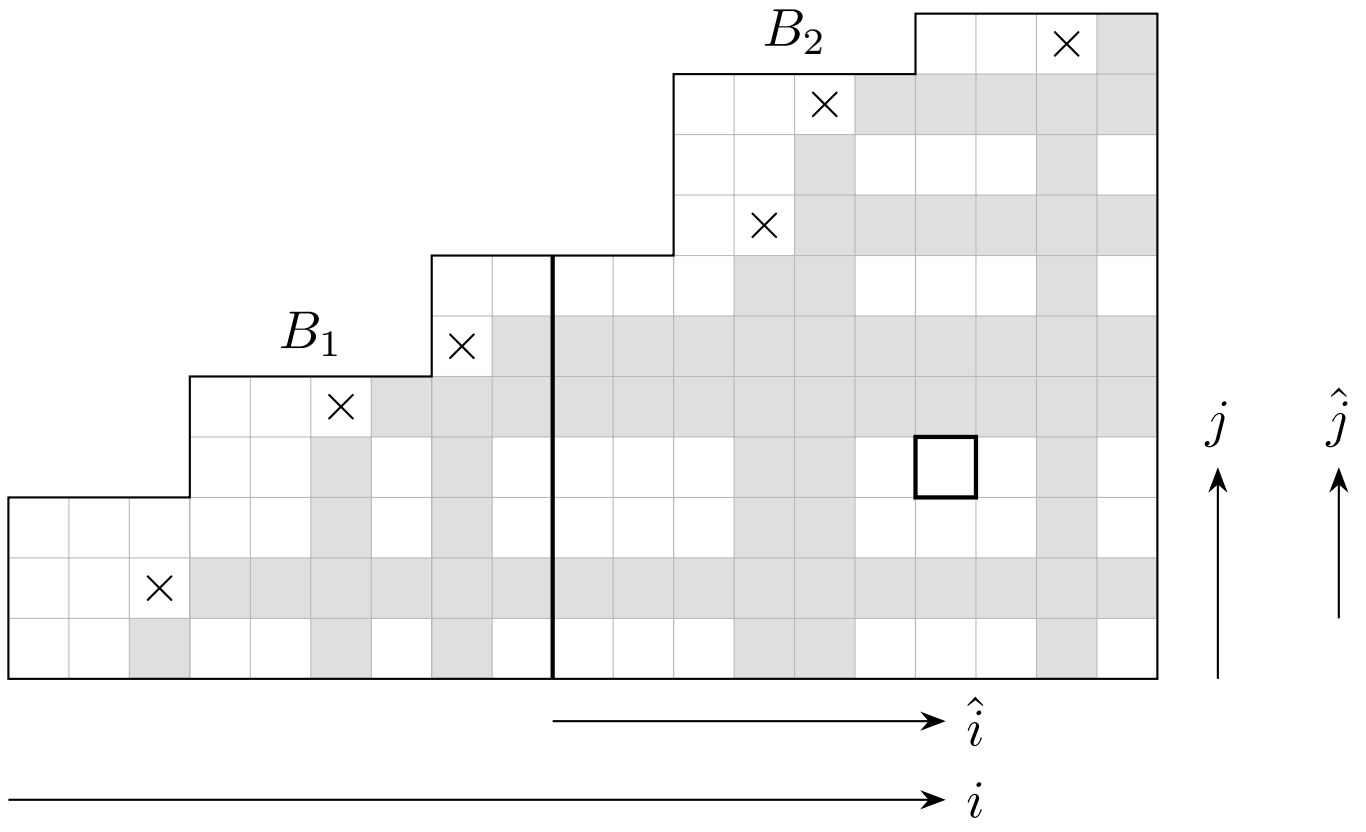

\begin{proof}
When $B_2$ has positive width, each nonattacking placement $P$ of $k$ rooks on $B=B_1+B_2$ corresponds uniquely to a pair of placements $(P_1,P_2)$, where $P_1$ is a placement of $k_1$ rooks on $B_1$, $P_2$ is a placement of $k_2$ rooks on $B_2^{(k_1)}$, and $k_1+k_2=k$; see \cref{fig:convolution}. Since $B_1+B_2$ is a Ferrers board, every row occupied by a rook in $B_1$ extends across the $B_2$-part. Thus the placement $P_1$ cancels all cells in precisely $k_1$ rows of $B_2$, and after these rows are deleted and the remaining rows are compressed, the cells of $U_B(P)$ lying in the $B_2$-part correspond exactly to the uncancelled cells $U_{B_2^{(k_1)}}(P_2)$. Conversely, for fixed $P_1$, each placement on $B_2^{(k_1)}$ lifts uniquely by restoring the deleted rows. The contribution of $P_1$ to $\rk_{k_1}(a;q;B_1)$ is independent of the placement on $B_2^{(k_1)}$.

Suppose $(i,j)$ is a cell in $U_B(P)$ that does not lie in $B_1$. Let $(\hat i,\hat j)$ be the coordinates of $(i,j)$ with respect to the board $B_2^{(k_1)}$ after this compression. Then $i=\hat i+l_1$ and $j=\hat j+r$, where $r$ is the number of rooks in $P_1$ whose row coordinate is less than $j$. Since $(i,j)$ is uncancelled, no rook of $P_1$ lies in row $j$, so $k_1-r$ is exactly the number of rooks of $P_1$ northwest of $(i,j)$. Hence
\[
\nw_{(i,j)}(P)=\nw_{(\hat i,\hat j)}(P_2)+k_1-r.
\]
It follows that
\[
i-j-\nw_{(i,j)}(P)=\hat i-\hat j-\nw_{(\hat i,\hat j)}(P_2)+l_1-k_1.
\]
Therefore, for fixed $P_1$, the product of the weights contributed by the cells in the $B_2$-part is the weight of $P_2$ counted with parameter $a q^{2(l_1-k_1)}$ on $B_2^{(k_1)}$. Summing over all such placements $P_2$ gives the factor
\[
\rk_{k_2}(a q^{2(l_1-k_1)};q;B_2^{(k_1)}),
\]
and then summing over $P_1$ and over all $k_1+k_2=k$ gives the result.
\end{proof}

\begin{lemma}\label[lemma]{lem:aq-convolution-n}
Let $B_1,\ldots,B_n$ be Ferrers boards such that $B_i$ has $l_i$ columns for $1\le i\le n$. If $B_1+\cdots+B_n$ is defined, then, for every integer $k\ge0$,
\[
\rk_k(a;q;B_1+\cdots+B_n)
=\sum_{k_1+\cdots+k_n=k}
\left(\prod_{s=1}^{n}\rk_{k_s}\left(aq^{2\sum_{t=1}^{s-1}(l_t-k_t)};q;B_s^{(k_1+\cdots+k_{s-1})}\right)\right),
\]
where the sum is taken over all weak compositions of $k$ into $n$ parts.
\end{lemma}

\begin{proof}
Induct on $n$, the case $n=1$ being immediate. Put $C:=B_1+\cdots+B_{n-1}$ and $\lambda:=l_1+\cdots+l_{n-1}$. By \cref{lem:aq-convolution-two},
\[
\rk_k(a;q;C+B_n)
=\sum_{\substack{K+k_n=k\\K,k_n\ge0}}\rk_K(a;q;C)\,
\rk_{k_n}(aq^{2(\lambda-K)};q;B_n^{(K)}).
\]
Expand the first factor by the induction hypothesis and set $K=k_1+\cdots+k_{n-1}$. The last parameter is then $aq^{2\sum_{t<n}(l_t-k_t)}$, giving exactly the stated product.
\end{proof}

\section{Rook-theoretic Sears transformations}\label{sec:sears}

We compare the convolution expansions of an adjacent-rectangle board and its conjugate, then specialize to three rectangles to obtain Sears' transformation. We also give a direct three-rectangle proof. We use the following notation for rectangular rook numbers.

\begin{definition}\label[definition]{def:R}
For integers $M,L,r$ with $L>0$, and for a parameter $\alpha$, define
\[
R_r(\alpha;M,L):=
\begin{cases}
\rk_r(\alpha;q;(M^L)),& M\ge0,\ 0\le r\le\min\{M,L\},\\
0,& \text{otherwise}.
\end{cases}
\]
For $L=0$, the board is empty regardless of $M$, so $R_0(\alpha;M,0)=1$ and $R_r(\alpha;M,0)=0$ for $r\ne0$. See \cref{lem:aq-rectangle} for the rectangular product formula.
\end{definition}

\begin{lemma}\label[lemma]{lem:conjugate-n}
Let $n\ge1$, let $l_1,\ldots,l_n$ be nonnegative integers, and let $m_1,\ldots,m_n$ be nonnegative integers with $0\le m_1\le\cdots\le m_n$. Let
\[
B=(m_1^{l_1})+\cdots+(m_n^{l_n})
\]
be a Ferrers board built from $n$ adjacent rectangles, and put $m_0:=0$. For $1\le j\le n$, define
\[
M_j:=l_{n-j+1}+\cdots+l_n,
\qquad
L_j:=m_{n-j+1}-m_{n-j}.
\]
Then the conjugate of $B$, padded on the left with zero-height columns to a total of $m_n$ columns, is given by
\[
B'=(M_1^{L_1})+\cdots+(M_n^{L_n}).
\]
\end{lemma}

\begin{proof}
For $1\le t\le n$, the rows at heights $m_{t-1}<h\le m_t$ have length $l_t+\cdots+l_n$. Reading these lengths from top to bottom gives $m_t-m_{t-1}$ columns of that height in the padded conjugate. Reindexing by $j=n-t+1$ yields $L_j$ columns of height $M_j$, as claimed.
\end{proof}

Expanding the rook number of a board and of its conjugate gives two multisums, one for each block decomposition.

\begin{theorem}\label{thm:multisum-rook}
Let $n\ge1$, let $l_1,\ldots,l_n$ be positive integers, and let $m_1,\ldots,m_n$ be nonnegative integers with $0\le m_1\le\cdots\le m_n$. Let
\[
B=(m_1^{l_1})+\cdots+(m_n^{l_n}),
\]
and let $M_j,L_j$ be as in \cref{lem:conjugate-n}. Also put
\[
\Lambda_j:=l_1+\cdots+l_j,
\qquad
\Lambda_0:=0.
\]
For a weak composition $(k_1,\ldots,k_n)$ write
\[
K_j:=k_1+\cdots+k_j,
\qquad
K_0:=0,
\]
and for a weak composition $(s_1,\ldots,s_n)$ write
\[
S_j:=s_1+\cdots+s_j,
\qquad
S_0:=0.
\]
Then, for every integer $k\ge0$, the two multisums below are equal:
\begin{align}
&\sum_{\substack{k_1+\cdots+k_n=k\\ k_1,\ldots,k_n\ge0}}\prod_{j=1}^{n}
R_{k_j}\bigl(aq^{2(\Lambda_{j-1}-K_{j-1})};m_j-K_{j-1},l_j\bigr)
\notag\\
&\quad =
\sum_{\substack{s_1+\cdots+s_n=k\\ s_1,\ldots,s_n\ge0}}\prod_{j=1}^{n}
R_{s_j}\left(aq^{2\left(\Lambda_n-m_n+\sum_{i=1}^{j-1}(L_i-s_i)\right)};M_j-S_{j-1},L_j\right).
\label{eq:multisum-rook}
\end{align}
In particular, if $m_n=\Lambda_n$, then the conjugation step introduces no global shift of the parameter $a$.
\end{theorem}

\begin{proof}
By \cref{lem:aq-convolution-n} and \cref{def:R}, the left-hand side is the rectangular convolution expansion of $\rk_k(a;q;B)$. Since $l_n>0$, the board has height $m_n$, so \cref{lem:conjugate-n} gives the ordinary conjugate $B'$ with blocks $(M_j^{L_j})$. By \cref{lem:conjugate-aq},
\[
\rk_k(a;q;B)=\rk_k(aq^{2(\Lambda_n-m_n)};q;B').
\]
Expanding the latter rook number by \cref{lem:aq-convolution-n} gives the right-hand side: its initial parameter is $aq^{2(\Lambda_n-m_n)}$, the preceding conjugate blocks contribute $q^{2\sum_{i<j}(L_i-s_i)}$, and the remaining height is $M_j-S_{j-1}$.
\end{proof}

A three-block example illustrates how the preceding blocks determine the factors in a summand.

\begin{remark}\label[remark]{rem:worked-three-block}
Take
\[
(l_1,l_2,l_3)=(2,1,2),\qquad (m_1,m_2,m_3)=(1,3,5),\qquad k=2.
\]
Then $(\Lambda_1,\Lambda_2,\Lambda_3)=(2,3,5)$ and the conjugate data are
\[
(M_1,M_2,M_3)=(2,3,5),\qquad (L_1,L_2,L_3)=(2,2,1).
\]
Since $m_3=\Lambda_3$, conjugation introduces no global shift of $a$.  On the left, the weak composition $(k_1,k_2,k_3)=(1,1,0)$ has $(K_1,K_2,K_3)=(1,2,2)$ and contributes
\[
R_1(a;1,2)\,R_1(aq^2;2,1)\,R_0(aq^2;3,2).
\]
The partial sum $K_{j-1}$ records the rooks already placed to the left: it lowers the next rectangle by $K_{j-1}$ rows and changes the weight parameter by $q^{2(\Lambda_{j-1}-K_{j-1})}$.  On the conjugate side, the composition $(s_1,s_2,s_3)=(1,0,1)$ has $(S_1,S_2,S_3)=(1,1,2)$ and contributes
\[
R_1(a;2,2)\,R_0(aq^2;2,2)\,R_1(aq^6;4,1).
\]
\end{remark}

We now record the three-rectangle specialization that yields the rook-theoretic Sears transformation.

\begin{theorem}\label{thm:rook-sears}
Let $b,c,d,m$ be nonnegative integers with $m\le b$. Then, for every integer $k\ge0$,
\begin{align}
&\sum_{j=0}^{k}R_j(a;m,b)R_{k-j}\bigl(aq^{2(b-j)};b+d-j,c+d\bigr)
\notag\\[-2pt]
&\quad =\sum_{j=0}^{k}R_j(a;d,c+d)R_{k-j}\bigl(aq^{2(c+d-j)};c+d+m-j,b\bigr).
\label{eq:rook-sears}
\end{align}
\end{theorem}

The specialization can be read directly from the block dimensions in \cref{thm:multisum-rook}.

\begin{proposition}\label[proposition]{prop:sears-from-multisum}
For $b,c,d>0$, \cref{thm:rook-sears} is the $n=3$ specialization of \cref{thm:multisum-rook} obtained from
\[
(l_1,l_2,l_3)=(b,c,d),\qquad (m_1,m_2,m_3)=(m,b,b+c+d).
\]
The direct proof below uses a padded conjugate so that the same collapses apply when a width vanishes.
\end{proposition}

\begin{proof}
For $b,c,d>0$, we have $\Lambda_3=m_3=b+c+d$, and the conjugate data are
\[
(M_1,M_2,M_3)=(d,c+d,b+c+d),\qquad
(L_1,L_2,L_3)=(c+d,b-m,m).
\]
Group the summands on the left by $k_1=j$, and those on the right by $s_1=j$ in \eqref{eq:multisum-rook}. For each fixed $j$, evaluate the two tails independently: summing the last two indices using \cref{lem:aq-convolution-two} and applying \cref{cor:aq-two-rect-equiv} collapses the left tail to $((b+d-j)^{c+d})$ and the right tail to $((c+d+m-j)^b)$, with parameters $aq^{2(b-j)}$ and $aq^{2(c+d-j)}$, respectively. Summing these evaluations over $j$ gives the two sides of \eqref{eq:rook-sears}, whose equality follows from \eqref{eq:multisum-rook}.
\end{proof}

\begin{proof}[Proof of \Cref{thm:rook-sears}]
We use the same three-rectangle construction as in \cref{thm:q-rook-transformation}. Normalizing the resulting rectangular rook factors gives Sears' transformation in \cref{cor:sears-balanced}.
Consider
\[
B=(m^b)+(b^c)+((b+c+d)^d).
\]
First split off $(m^b)$. A nonzero first factor prescribes $j\le m\le b$ rooks, leaving the tail
\[
C^{(j)}=((b-j)^c)+((b+c+d-j)^d).
\]
Its height difference is $c+d$, the sum of its widths. Thus \cref{cor:aq-two-rect-equiv} replaces it by $((b+d-j)^{c+d})$. The convolution formula \cref{lem:aq-convolution-two} gives
\begin{equation}\label{eq:first-aq-eval}
\rk_k(a;q;B)=\sum_{j=0}^{k}R_j(a;m,b)R_{k-j}\bigl(aq^{2(b-j)};b+d-j,c+d\bigr).
\end{equation}

By \cref{lem:conjugate-n}, the conjugate of $B$, padded on the left to $b+c+d$ columns, is
\[
B'=(d^{c+d})+((c+d)^{b-m})+((b+c+d)^m).
\]
Let $H$ be the maximum column height of $B$ and $\widetilde B$ its ordinary conjugate. Since $B'$ has $b+c+d$ columns, it is $(0^s)+\widetilde B$ with $s=b+c+d-H$. The shift from the padding and \cref{lem:conjugate-aq} give
\[
\rk_k(a;q;B')=\rk_k(aq^{2s};q;\widetilde B)=\rk_k(a;q;B).
\]

Now split off $(d^{c+d})$. A nonzero first factor forces $j\le\min\{d,c+d\}$; the tail
\[
D^{(j)}=((c+d-j)^{b-m})+((b+c+d-j)^m)
\]
has height difference $b=(b-m)+m$. By \cref{cor:aq-two-rect-equiv}, it collapses to $((c+d+m-j)^b)$. Applying \cref{lem:aq-convolution-two} gives
\begin{equation}\label{eq:second-aq-eval}
\rk_k(a;q;B')=\sum_{j=0}^{k}R_j(a;d,c+d)R_{k-j}\bigl(aq^{2(c+d-j)};c+d+m-j,b\bigr).
\end{equation}
Equating \eqref{eq:first-aq-eval} and \eqref{eq:second-aq-eval} proves \eqref{eq:rook-sears}.
\end{proof}

Substituting the rectangular product formula from \cref{lem:aq-rectangle} into \cref{thm:rook-sears} and simplifying with the shifted-factorial identities in \cite[Appendix~I]{GRbook} gives Sears' transformation for terminating balanced $_4\phi_3$ series.

\begin{corollary}\label[corollary]{cor:sears-balanced}
For nonnegative integers $b,c,d,m,k$ with $m\le b$ and $k\le\min\{b,c+d\}$,
\begin{align}
&{}_4\phi_3\!\left[
\begin{matrix}
q^{-k},\ q^{-b},\ q^{-m},\ a^{-1}q^{1+m-b}\\
q^{-b-d},\ a^{-1}q^{1-b-c},\ q^{1+c+d-k}
\end{matrix};q,q\right]
\notag\\
&\quad =
\frac{(q^{-b},q^{-m-c-d},a^{-1}q^{1-b-c-d+m};q)_k}
{(q^{-c-d},q^{-b-d},a^{-1}q^{1-b-c};q)_k}
\notag\\[-2pt]
&\qquad\times
{}_4\phi_3\!\left[
\begin{matrix}
q^{-k},\ q^{-c-d},\ q^{-d},\ a^{-1}q^{1-c}\\
q^{-m-c-d},\ a^{-1}q^{1-b-c-d+m},\ q^{1+b-k}
\end{matrix};q,q\right].
\label{eq:sears}
\end{align}
\end{corollary}

\begin{proof}
Let $T_j$ and $U_j$ be the summands on the two sides of \cref{thm:rook-sears}. The bound on $k$ ensures that $T_0$ and $U_0$ are nonzero for generic $a$. Dividing each side by its initial summand and applying the rectangular product formula gives the two terminating $_4\phi_3$ series in \eqref{eq:sears}. The same formula gives the prefactor
\[
\frac{U_0}{T_0}
=
\frac{(q^{-b},q^{-m-c-d},a^{-1}q^{1-b-c-d+m};q)_k}
{(q^{-c-d},q^{-b-d},a^{-1}q^{1-b-c};q)_k}.
\]
\Cref{thm:rook-sears} now gives \eqref{eq:sears} for generic $a$, and hence at all admissible values. Both series are balanced, since the product of the lower parameters is $q$ times the product of the upper parameters.
\end{proof}

For fixed $k$, the integral form of Sears' transformation determines the identity for generic parameters.

\begin{remark}\label[remark]{rem:polynomial-sears}
Fix $k$ and write
\[
x=q^{-b},\qquad y=q^{-m},\qquad z=q^{-c},\qquad w=q^{-d},\qquad \alpha=a^{-1}.
\]
After clearing denominators, the difference between the two sides is a Laurent polynomial in $x,y,z,w,\alpha$. For each admissible integer tuple $(b,m,c,d)$, it vanishes identically in $\alpha$, since the rook proof holds for generic $\alpha$. With $m,c,d$ fixed and $c+d\ge k$, varying $b\ge\max(m,k)$ then gives infinitely many distinct zeros in $x=q^{-b}$. Apply the same argument to the resulting coefficients, varying $m\ge0$, then $c\ge\max(0,k-d)$, and finally $d\ge0$. Since $q$ is nonzero and is not a root of unity, each step gives infinitely many distinct zeros. Thus the Laurent polynomial vanishes identically.

With
\[
A_1=x,\qquad A_2=y,\qquad A_3=\alpha qx/y,
\]
and
\[
B_1=xw,\qquad B_2=\alpha qxz,\qquad B_3=q^{1-k}/(zw),
\]
the balancing condition becomes
\[
B_1B_2B_3=q\,q^{-k}A_1A_2A_3.
\]
Conversely, for generic upper parameters $q^{-k},A_1,A_2,A_3$ and lower parameters $B_1,B_2,B_3$ satisfying $B_1B_2B_3=q^{1-k}A_1A_2A_3$, take
\[
x=A_1,\qquad y=A_2,\qquad
\alpha=\frac{A_2A_3}{qA_1},\qquad w=\frac{B_1}{A_1},\qquad z=\frac{B_2}{A_2A_3}.
\]
The balancing condition gives $B_3=q^{1-k}/(zw)$, so \eqref{eq:sears} recovers the full generic Sears transformation.
\end{remark}

\Needspace{6\baselineskip}
\subsubsection*{Askey--Wilson parameters}
In the notation of \cref{rem:polynomial-sears}, put $u=\alpha qx/y$ and choose $a_1,t$ with $a_1t=y$ and $a_1/t=u$. Set
\[
(a_1a_2,a_1a_3,a_1a_4)=(xw,\alpha qxz,q^{1-k}/(zw)).
\]
The left series in \eqref{eq:sears} is the degree-$k$ Askey--Wilson series at $\xi=(t+t^{-1})/2$ with $a_1$ distinguished. For generic parameters, reversing the right series and dividing by its last summand $\tau_k$ gives the presentation with $a_4$ distinguished. The Sears prefactor times $\tau_k$ is $F_4/F_1$, where $F_i=a_i^{-k}\prod_{r\ne i}(a_i a_r;q)_k$. Thus \eqref{eq:sears} interchanges the roles of $a_1$ and $a_4$. Before substituting the board parameter values, cancel the lower shifted factorials against $F_4$, since $\tau_k$ vanishes when $d<k$.

\section{The multisum transformation and its single-sum evaluation}\label{sec:basic-multisum}

\subsection{Normalized multisums}

We normalize \cref{thm:multisum-rook}, retaining the adjacent partial sums $K_j,S_j$ that record the cumulative rook choices. Retain the notation of \cref{thm:multisum-rook} and put
\[
\Delta_j:=\Lambda_n-m_n+\sum_{i=1}^{j}L_i,
\qquad \Delta_0:=\Lambda_n-m_n,
\]
\[
A_j:=a^{-1}q^{1-2\Lambda_{j-1}-l_j+m_j},
\qquad
B_j:=a^{-1}q^{1-2\Delta_{j-1}-L_j+M_j}.
\]
For fixed $k$, let $\mathcal A_k$ be the set of weak compositions $(k_1,\ldots,k_n)$ of $k$ satisfying
\[
k_j\le l_j,\qquad K_j\le m_j\qquad(1\le j\le n),
\]
and let $\mathcal B_k$ be the set of weak compositions $(s_1,\ldots,s_n)$ of $k$ satisfying
\[
s_j\le L_j,\qquad S_j\le M_j\qquad(1\le j\le n).
\]
We first normalize the rook number of a single rectangular block so that its endpoint factors telescope across adjacent blocks.

\begin{lemma}\label[lemma]{lem:one-block-normalization}
Let $l,m,K,r$ be nonnegative integers with $r\le l$ and $K+r\le m$, and let $\lambda$ be an integer. Then
\begin{align*}
&R_r\bigl(aq^{2(\lambda-K)};m-K,l\bigr)\\
&\quad=q^{r-l(m+K)}
\frac{(q^{-l};q)_r}{(q;q)_r(1-q)^r}
(q^{-m+K},a^{-1}q^{1-2\lambda-l+m+K};q)_r\\
&\qquad\quad\times
\frac{(aq^{1+2(\lambda+l)-2m};q^2)_m}
     {(aq^{1+2\lambda-2m};q^2)_m}
\frac{(a^{-1}q^{1-2\lambda};q^2)_K}
     {(a^{-1}q^{1-2(\lambda+l)};q^2)_{K+r}}.
\end{align*}
\end{lemma}

\begin{proof}
Apply \cref{lem:aq-rectangle} with parameter $aq^{2(\lambda-K)}$, height $m-K$, and width $l$. The shifted-factorial inversion and splitting identities~\cite[(I.14), (I.17), (I.20)]{GRbook} give the stated formula. The final quotient is written with endpoints $\lambda$ and $\lambda+l$ so that it telescopes across adjacent blocks.
\end{proof}

Applying this normalization to each block in \cref{thm:multisum-rook} gives a transformation of basic hypergeometric multisums.

\begin{theorem}\label{thm:basic-multisum}
Under the hypotheses of \cref{thm:multisum-rook}, for every integer $k\ge0$,
\begin{align}
&\sum_{(k_1,\ldots,k_n)\in\mathcal A_k}
q^{-\sum_{j=1}^{n}l_jK_{j-1}}
\prod_{j=1}^{n}
\frac{(q^{-l_j};q)_{k_j}}{(q;q)_{k_j}}
(q^{-m_j+K_{j-1}},A_jq^{K_{j-1}};q)_{k_j}
\notag\\
&\quad=
\sum_{(s_1,\ldots,s_n)\in\mathcal B_k}
q^{-\sum_{j=1}^{n}L_jS_{j-1}}
\prod_{j=1}^{n}
\frac{(q^{-L_j};q)_{s_j}}{(q;q)_{s_j}}
(q^{-M_j+S_{j-1}},B_jq^{S_{j-1}};q)_{s_j}.
\label{eq:basic-multisum}
\end{align}
\end{theorem}

\begin{proof}
Apply \cref{lem:one-block-normalization} to each block of $B$. The area and block factors independent of the composition have product $\rk_0(a;q;B)$, as the case $k=0$ shows. The endpoint quotients telescope, so the left-hand sum $\mathcal S_{B,k}(a)$ satisfies
\[
\frac{\rk_k(a;q;B)}{\rk_0(a;q;B)}
=\frac{q^k\,\mathcal S_{B,k}(a)}
{(1-q)^k(a^{-1}q^{1-2\Lambda_n};q^2)_k}.
\]
For the conjugate $B'$, use $a'=aq^{2(\Lambda_n-m_n)}$ by \cref{lem:conjugate-aq}. The same calculation gives the right-hand sum with block parameters $B_j$ and the same endpoint factor, since $a'^{-1}q^{1-2m_n}=a^{-1}q^{1-2\Lambda_n}$. Conjugation preserves both rook numbers in the ratio, so the sums agree.
\end{proof}

\Needspace{7\baselineskip}
The polynomial argument of \cref{rem:polynomial-sears} also extends the multisum transformation to generic parameters.

\begin{theorem}\label{prop:generic-basic-multisum}
Let $n\ge1$, let $x_1,\ldots,x_n,y_1,\ldots,y_n,\alpha$ be generic nonzero parameters, and set $y_0:=1$.
Define
\[
X_j:=x_1\cdots x_j,\quad X_0:=1,\quad
\widehat X_j:=x_{n-j+1}\cdots x_n,\quad
Z_j:=\frac{y_{n-j+1}}{y_{n-j}},
\]
\[
A_j:=\alpha q\frac{X_{j-1}^2x_j}{y_j},
\qquad
B_j:=\alpha q\frac{X_n^2}{\widehat X_jy_{n-j}y_{n-j+1}}.
\]
Then for every integer $k\ge0$,
\begin{align}
&\sum_{k_1+\cdots+k_n=k}
\prod_{j=1}^{n}
x_j^{K_{j-1}}
\frac{(x_j;q)_{k_j}}{(q;q)_{k_j}}
(y_jq^{K_{j-1}},A_jq^{K_{j-1}};q)_{k_j}
\notag\\
&\quad=
\sum_{s_1+\cdots+s_n=k}
\prod_{j=1}^{n}
Z_j^{S_{j-1}}
\frac{(Z_j;q)_{s_j}}{(q;q)_{s_j}}
(\widehat X_jq^{S_{j-1}},B_jq^{S_{j-1}};q)_{s_j}.
\label{eq:generic-basic-multisum}
\end{align}
Both sums are over weak compositions of $k$, with partial sums $K_j,S_j$ as in \cref{thm:multisum-rook}. For $n\ge2$, eliminating the last index on each side gives the equivalent form
\begin{align}
&(x_n,y_n,A_n;q)_k
\sum_{\substack{k_1,\ldots,k_{n-1}\ge0\\ K_{n-1}\le k}}
q^{K_{n-1}}
\frac{(q^{-k};q)_{K_{n-1}}}{(q^{1-k}/x_n;q)_{K_{n-1}}}
\prod_{j=1}^{n-1}
x_j^{K_{j-1}}
\frac{(x_j;q)_{k_j}}{(q;q)_{k_j}}
\frac{(y_j,A_j;q)_{K_j}}
     {(y_{j+1},A_{j+1};q)_{K_j}}
\notag\\
&\quad=(Z_n,\widehat X_n,B_n;q)_k
\sum_{\substack{s_1,\ldots,s_{n-1}\ge0\\ S_{n-1}\le k}}
q^{S_{n-1}}
\frac{(q^{-k};q)_{S_{n-1}}}{(q^{1-k}/Z_n;q)_{S_{n-1}}}
\prod_{j=1}^{n-1}
Z_j^{S_{j-1}}
\frac{(Z_j;q)_{s_j}}{(q;q)_{s_j}}
\frac{(\widehat X_j,B_j;q)_{S_j}}
     {(\widehat X_{j+1},B_{j+1};q)_{S_j}}.
\label{eq:generic-one-index-shorter}
\end{align}
\end{theorem}

\begin{proof}
At integral specializations, the sums in \eqref{eq:basic-multisum} may first be extended from $\mathcal A_k$ and $\mathcal B_k$ to all weak compositions of $k$: if a support inequality first fails, then one of the factors $(q^{-l_j};q)_{k_j}$, $(q^{-m_j+K_{j-1}};q)_{k_j}$, $(q^{-L_j};q)_{s_j}$, or $(q^{-M_j+S_{j-1}};q)_{s_j}$ vanishes.
Put
\[
x_j=q^{-l_j},\qquad y_j=q^{-m_j},\qquad \alpha=a^{-1},\qquad y_0:=1.
\]
With these substitutions, \eqref{eq:generic-basic-multisum} agrees with the full-sum version of \eqref{eq:basic-multisum}. After clearing denominators, apply the successive-variable argument of \cref{rem:polynomial-sears}. For fixed ordered heights and fixed $l_1,\ldots,l_{n-1}$, varying $l_n$ through all sufficiently large integers gives infinitely many values of $x_n=q^{-l_n}$, even on the grid $\Lambda_n\ge\max(k,m_n)$. The resulting coefficients vanish for every choice of the preceding positive widths, so we eliminate $x_{n-1},\ldots,x_1$ in turn. We then eliminate $y_n,\ldots,y_1$ in descending order, varying each $m_j\ge m_{j-1}$ with the lower-indexed heights fixed. Since $\alpha$ is arbitrary away from poles, the cleared Laurent polynomial vanishes identically.

For $n\ge2$, substitute $k_n=k-K_{n-1}$ and $s_n=k-S_{n-1}$ in \eqref{eq:generic-basic-multisum}. For $0\le K\le k$, we have
\[
x^K\frac{(x;q)_{k-K}}{(q;q)_{k-K}}
=\frac{(x;q)_k}{(q;q)_k}\,
q^K\frac{(q^{-k};q)_K}{(q^{1-k}/x;q)_K}.
\]
Split the remaining shifted factorials using $(v;q)_{u+w}=(v;q)_u(vq^u;q)_w$ and collect the factors at each partial sum. Multiplying both sides by $(q;q)_k$ gives \eqref{eq:generic-one-index-shorter}.
\end{proof}

\Needspace{6\baselineskip}
\subsubsection*{The two-block case}
For $n=2$, \eqref{eq:generic-one-index-shorter} gives the second form of Sears' transformation~\cite[Eq.~(17.9.14)]{DLMF17}, with termination $k$ and Sears parameters
\[
(a,b,c;d,e,f)=(y_1,x_1,A_1;q^{1-k}/x_2,y_2,A_2).
\]
Indeed $ef=abc\,x_2$, so $def=abcq^{1-k}$. Dividing by the left prefactor gives the Sears ratio
\[
\frac{(y_1,x_1x_2,B_2;q)_k}{(x_2,y_2,A_2;q)_k}
=\frac{(a,ef/(ac),ef/(ab);q)_k}{(ef/(abc),e,f;q)_k}.
\]
Conversely, a generic balanced sextuple is recovered by taking $x_1=b$, $y_1=a$, $y_2=e$, $x_2=q^{1-k}/d$, and $\alpha=ac/(qb)$.

\Needspace{8\baselineskip}
\subsection{Single-sum evaluation by divided differences}\label{subsec:divided-differences}

For a Ferrers board $B$ with column heights $v_1,\ldots,v_N$, put $\rho_i=v_i-i+1$ and $H=N-k$, where $0\le k\le N$. In the rest of this section write $(x)_h=(x;q)_h$, with the same convention for lists of parameters. The variable $\lambda_z=q^{-z}+aq^z$ makes each factor in \cref{thm:factorization-aq} linear.
\[
[z+d]_{a q^{-2d};q}=\gamma_d(\lambda_z-\lambda_{-d}),
\qquad \gamma_d=\frac{q^{1-d}}{(1-q)(1-aq^{1-2d})}.
\]
Define
\[
F_B(L)=\prod_{i=1}^{N}(L-\lambda_{-\rho_i}),\qquad
G_B=\prod_{i=1}^{N}\gamma_{\rho_i},\qquad
g_j=\prod_{u=0}^{j-1}\gamma_{-u}
=\frac{q^{\binom{j+1}{2}}}{(1-q)^j(aq;q^2)_j}.
\]
The factorization is now the Newton expansion of $G_B F_B(L)$, with coefficient $\rk_{N-j}(a;q;B)g_j$ at $\prod_{u=0}^{j-1}(L-\lambda_u)$. It follows that
\begin{equation}\label{eq:rook-divided-difference}
\begin{aligned}
&\rk_k(a;q;B)=\frac{G_B}{g_H}\,F_B[\lambda_0,\ldots,\lambda_H],\\
&F_B[\lambda_0,\ldots,\lambda_H]
 =\sum_{h=0}^{H}\frac{F_B(\lambda_h)}
  {\prod_{0\le u\le H,\ u\ne h}(\lambda_h-\lambda_u)} .
\end{aligned}
\end{equation}
We take $a$ generic so that the nodes are distinct and use the resulting rational identity at regular specializations. Monicity gives $\rk_0(a;q;B)=G_B/g_N$.

Put $P_B(u;a)=\prod_{i=1}^N(1-q^{\rho_i}u)(1-aq^{-\rho_i}u)$, so that $F_B(\lambda_h)=q^{-Nh}P_B(q^h;a)$. The difference of two nodes is $\lambda_h-\lambda_u=q^{-h}(1-q^{h-u})(1-aq^{h+u})$. Splitting the product at $u=h$ and reversing the factors with negative powers of $q$ gives
\[
\frac{F_B(\lambda_h)}{\prod_{0\le u\le H,\ u\ne h}(\lambda_h-\lambda_u)}
=\frac{(-1)^Hq^{\binom{H+1}{2}}}{(q,aq)_H}
\frac{1-aq^{2h}}{1-a}\frac{(a,q^{-H})_h}{(q,aq^{H+1})_h}
q^{-kh}P_B(q^h;a).
\]
The factor $1-aq^{2h}$ comes from omitting $u=h$ from $\prod_{u=0}^{H}(1-aq^{h+u})$. Write $T_B(h;a)=V_h(a,H,k)P_B(q^h;a)$, where
\begin{equation}\label{eq:very-well-poised-kernel}
V_h(a,H,k)=\frac{1-aq^{2h}}{1-a}
           \frac{(a,q^{-H})_h}{(q,aq^{H+1})_h}\,q^{-kh}.
\end{equation}

For an adjacent-rectangle board with $N=\Lambda_n$, use the normalization $\mathcal S_{B,k}(a)$ from the proof of \cref{thm:basic-multisum}. Substituting $\rk_k/\rk_0=(g_N/g_H)F_B[\lambda_0,\ldots,\lambda_H]$ there and using
\[
(a^{-1}q^{1-2N};q^2)_k
 =(-1)^ka^{-k}q^{k^2-2Nk}(aq^{2H+1};q^2)_k
\]
gives the single-sum evaluation
\begin{align}
\sum_{h=0}^{H}T_B(h;a)&=\mathcal C(N,k;a)\,\mathcal S_{B,k}(a),
 \label{eq:normalized-single-sum}\\
\mathcal C(N,k;a)&=(-1)^Na^k q^{-\binom{N+1}{2}-k(k-1)+2Nk}(aq,q)_H .
 \notag
\end{align}

\Needspace{7\baselineskip}
As $a\to\infty$, the basis factors become $[z-u]_q=q^{-u}([z]_q-[u]_q)$. Divided differences at $[h]_q$ then give the $q$-rook formula below.
\[
\rk_k(q;B)=\frac{1}{[H]_q!}
  \sum_{h=0}^{H}(-1)^{H-h}q^{\binom{H-h}{2}}\qbinom{H}{h}
                     \prod_{i=1}^{N}[h+\rho_i]_q.
\]
\Needspace{7\baselineskip}
\subsection{Relation to Andrews' transformation}\label{subsec:andrews}

Write $x_j=q^{-l_j}$, $y_j=q^{-m_j}$, and $X_j=x_1\cdots x_j$, with $X_0=1$. With the widths fixed, first take the $y_j$ to be generic. In Andrews' terminating very-well-poised series, take
\[
b_j=\frac{qX_{j-1}}{y_j},\qquad c_j=\frac{ay_j}{X_j},\qquad
d_j=\frac{aq}{b_j},\qquad e_j=\frac{aq}{c_j}.
\]
The series terminates at $H=N-k$ and has argument $q^H\prod_j x_j=q^{-k}$. The relations $c_j=d_jq^{l_j}$ and $b_j=e_jq^{l_j}$ give the Karlsson--Minton parameter differences. Put $D=\prod_{j=1}^n(d_j,e_j)_{l_j}$, which specializes to $P_B(1;a)$ at the board values. The divided-difference formula of \cref{subsec:divided-differences} gives
\[
\begin{aligned}
r_k(a;q;B)&=
\frac{(-1)^H(1-q)^H(aq;q^2)_H\,G_B}{(q,aq)_H}\\
&\quad\times\left.
\left[
D\,
{}_{2n+4}\phi_{2n+3}\!\left[
\begin{matrix}
a,\ q\sqrt a,\ -q\sqrt a,\ q^{-H},\
b_1,c_1,\ldots,b_n,c_n\\
\sqrt a,\ -\sqrt a,\ aq^{H+1},\
d_1,e_1,\ldots,d_n,e_n
\end{matrix};q,q^{-k}\right]
\right]\right|_{y_j=q^{-m_j}} .
\end{aligned}
\]

To evaluate the bracket, multiply each summand $W_h$ of the series by $D$ and cancel before substituting the board values. Splitting the shifted factorials using the two parameter relations above gives
\[
DW_h=V_h(a,H,k)\prod_{j=1}^n(d_jq^h,e_jq^h)_{l_j}.
\]
At $y_j=q^{-m_j}$, the product on the right is $P_B(q^h;a)$, so the summand becomes $T_B(h;a)$. This order of evaluation applies also when $D$ vanishes and individual $W_h$ have poles.

In the limit $a\to\infty$, this formula reduces to the $q$-rook inversion at the end of \cref{subsec:divided-differences}. On regular boards, i.e., when $m_j\ge\Lambda_j$ for all $j$, that inversion is Haglund's Lemma~5.1, Eq.~(49), with his cycle parameter $y$ set to $1$~\cite{HaglundRookHypergeom}. Haglund's Lemma~5.2 gives its terminating basic hypergeometric form.

Andrews' multiple Watson transformation~\cite[Theorem~4]{AndrewsWatson} expresses the series $W=\sum_{h=0}^{H}W_h$ as
\begin{equation}\label{eq:andrews-full-composition}
 W=(aq,q)_H\sum_{r_1+\cdots+r_n=H}
     \prod_{j=1}^n x_j^{R_{j-1}}\frac{(x_j)_{r_j}}{(q)_{r_j}}
     \frac{(b_j,c_j)_{R_{j-1}}}{(d_j,e_j)_{R_j}},
 \qquad R_j=\sum_{i=1}^j r_i,\quad R_0=0,
\end{equation}
with nonnegative $r_j$ and $x_j=aq/(b_jc_j)$. Eliminating $r_n$ before imposing the integral widths, using the reversal identity in the proof of \cref{prop:generic-basic-multisum}, recovers the version in~\cite[Eq.~(2.2)]{GuoSchlosserAndrews} with prefactor $(aq,x_n)_H/(d_n,e_n)_H$.

Multiply \eqref{eq:andrews-full-composition} by $D$ with the $y_j$ still generic. The factor $(q^{-l_j})_{r_j}$ restricts the sum to $r_j\le l_j$. Set $r_j=l_j-k_j$, so that $R_j=\Lambda_j-K_j$ and $\sum_j k_j=k$. Splitting the endpoint factorials in block $j$ leaves
\[
(d_jq^{R_j},e_jq^{R_j})_{k_j}
  =(q^{1-K_j}/A_j,q^{1-K_j}/y_j)_{k_j}.
\]
Invert these two factors and rewrite $(q^{-l_j})_{l_j-k_j}/(q)_{l_j-k_j}$ in terms of $(q^{-l_j})_{k_j}/(q)_{k_j}$. Including $x_j^{R_{j-1}}$, the resulting block factor is the corresponding factor on the left of \eqref{eq:generic-basic-multisum} multiplied by
\[
(-1)^{l_j}a^{k_j}q^{E(\Lambda_j,K_j)-E(\Lambda_{j-1},K_{j-1})},
\qquad E(L,K)=-\binom{L+1}{2}+2LK-K(K-1).
\]
The exponents telescope to $E(N,k)$. The signs and powers of $a$ give $(-1)^Na^k$, and the prefactor $(aq,q)_H$ in \eqref{eq:andrews-full-composition} completes $\mathcal C(N,k;a)$ in \eqref{eq:normalized-single-sum}.

\subsubsection*{Conjugation on the board parameter grid}
Let $M=m_n$ and $s=N-M$. By \cref{lem:conjugate-aq}, the ordinary conjugate $B'$ uses $a'=aq^{2s}$, hence $\alpha'=\alpha q^{-2s}=\alpha(X_n/y_n)^2$. For conjugate block $j$ put $t=n-j+1$. Then $x'_j=Z_j$, $y'_j=\widehat X_j$, and $X'_{j-1}=y_n/y_t$, which give
\[
 A'_j=\frac{\alpha' q (X'_{j-1})^2x'_j}{y'_j}
     =\frac{\alpha q X_n^2}{\widehat X_jy_ty_{t-1}}=B_j.
\]
This is the parameter on the right of \eqref{eq:generic-basic-multisum}.

Let $s=N-M\ge0$, and pad the ordinary conjugate $B'$ with $s$ leading zero-height columns to form $\overline B$. The padding shifts the weight parameter from $a$ on $\overline B$ to $a'=aq^{2s}$ on $B'$. Put $U_t=m_t-\Lambda_{t-1}$, $V_t=m_t-\Lambda_t$, and $V_0=0$. Block $t$ of $B$ contributes the integer offsets in $(V_t,U_t]$, the corresponding block of $\overline B$ contributes those in $(V_{t-1},U_t]$, and the padding contributes $(V_n,0]$. The differences of these interval multisets telescope, so $B$ and $\overline B$ have the same offset multiset. Hence $P_B(u;a)=P_{\overline B}(u;a)$, and their regularized summands agree term by term.

The padding offsets $0,-1,\ldots,1-s$ give
\[
P_B(u;a)=(q^{1-s}u,au)_s\,P_{B'}(q^{-s}u;a'),\qquad a'=aq^{2s}.
\]
Thus $T_B(h;a)=0$ for $h<s$. For $k\le M$, set $h=s+t$ and split the shifted factorials in $V_{s+t}$ at $s$. Combining them with the padding factor gives
\begin{align}
T_B(s+t;a)&=\eta_s\,T_{B'}(t;a')\qquad(0\le t\le M-k),
 \label{eq:single-sum-conjugate-shift}\\
\eta_s&=q^{-ks}\frac{(aq)_{2s}(q^{-H})_s}{(aq^{H+1})_s}
       =\frac{\mathcal C(N,k;a)}{\mathcal C(M,k;a')}.\notag
\end{align}
The last equality follows from \eqref{eq:normalized-single-sum} by inverting $(q^{-H})_s$. Hence the surviving summands agree after division by their respective normalization constants. If $k>M$, the padded and original sums have only vanishing terms. For $M>N$, pad $B$ by $M-N$ columns at parameter $a'$ and reverse the roles of the boards in the comparison.

On the grid $N\ge\max(k,M)$, the padding block in $\overline B$ contributes no rooks. Applying Andrews' transformation \eqref{eq:andrews-full-composition} with complemented indices to $B$ and $\overline B$ gives the left- and right-hand sides of \eqref{eq:generic-basic-multisum}, respectively, after division by the common normalization $\mathcal C(N,k;a)$. Their regularized single sums agree term by term. The density argument in the proof of \cref{prop:generic-basic-multisum} extends the equality from this grid to generic parameters.

\section{Concluding remarks}

Replacing two adjacent rectangles by a rook-equivalent rectangle in the three-rectangle construction gives a direct proof of Sears' transformation and realizes the Askey--Wilson parameter interchange at the board parameter values. Board conjugation gives two rook expansions of the multisum identity, and divided differences of the rook factorization explain why both lead to the same terminating series in Andrews' multivariate extension of Watson's transformation.

\section*{Acknowledgments}
The first author gratefully acknowledges support from an Indo-Russian project, grant number DST/INT/RUS/RSF/P41/2021. The second author's research was partly supported by the Austrian Science Fund (FWF), grant P32305, \doi{10.55776/P32305}.

\Needspace{4\baselineskip}
\section*{Competing Interests}
The authors declare no competing interests.

\section*{Declaration of AI-assisted tools}

The authors wrote the initial draft and subsequently used OpenAI Prism to revise the exposition and perform numerical checks. ChatGPT assisted with a mathematical audit and with the divided-difference derivation and its comparison with Andrews' transformation in Section~5. The authors take full responsibility for the contents of the manuscript.

\end{document}